\documentclass[12pt]{amsart}
\usepackage{stmaryrd}
\usepackage{booktabs}
\usepackage{booktabs,longtable,array}
\usepackage{silence}
\usepackage{upgreek}
\usepackage{amssymb}
\usepackage{faktor}
\usepackage[all,cmtip]{xy}
\usepackage{amsmath} 
\usepackage{mathrsfs}
\usepackage{tikz}
\usepackage{tikz-cd}
\usepackage{enumitem}
\usepackage{mathtools}
\usepackage[mathcal]{euscript}
\usepackage{graphicx}
\usepackage{url}
\usepackage{hyperref}
\usepackage[T1]{fontenc}
\usepackage{bbm}
\usepackage{threeparttable}

\usetikzlibrary{shapes.geometric}
\usetikzlibrary{decorations.markings}
\usetikzlibrary{patterns,decorations.pathreplacing}

\hypersetup{colorlinks=true,linkcolor=blue}

\usepackage{ragged2e}

\newtheorem*{T1}{Theorem \ref{theorem: torsion of all orders in unordered configuration space}}

\newcommand{\thmtextunorderedtorsion}{
If $n\ge 2$,
\[
  H_{n-1}\big(\UConf_{n}( K_{n+1,2n-1})\big)_\text{tors} \ \cong\ \bigoplus_{i=0}^{n-2} \big(\bbZ/(n-i)\bbZ\big)^{\binom{2n-1}{i}-\binom{2n-1}{i-1}}.
\]
}

\newcommand{\Conf}{\mathrm{Conf}}
\newcommand{\UConf}{\mathrm{UConf}}

\newcommand{\sgn}{\mathrm{sgn}}

\DeclareMathOperator*{\im}{\mathrm{im}}

\definecolor{coloryellow}{RGB}{240,228,66}
\definecolor{colorskyblue}{RGB}{86,180,233}
\definecolor{colorvermillion}{RGB}{213,94,0}

\DeclareMathOperator{\coker}{coker}

\newcommand{\bbZ}{\mathbb{Z}}

\DeclareSymbolFont{sfletters}{OT1}{cmss}{m}{n}
\DeclareMathSymbol{\sTheta}{\mathord}{sfletters}{"02}

\theoremstyle{definition}
\newtheorem{definition}{Definition}[section]

\theoremstyle{plain}
\newtheorem{proposition}[definition]{Proposition}
\newtheorem{lemma}[definition]{Lemma}
\newtheorem{corollary}[definition]{Corollary}
\newtheorem{theorem}[definition]{Theorem}

\theoremstyle{remark}
\newtheorem{remark}[definition]{Remark}
\newtheorem{question}[definition]{Question}

\makeatletter
\@addtoreset{definition}{section}
\makeatother

\usepackage{marginnote}
    \DeclareFontFamily{U}{wncy}{}
    \DeclareFontShape{U}{wncy}{m}{n}{<->wncyr10}{}
    \DeclareSymbolFont{mcy}{U}{wncy}{m}{n}
    \DeclareMathSymbol{\Sha}{\mathord}{mcy}{"58}

\newsavebox{\foobox}

\title{The homology of unordered graph configuration spaces admit torsion of every order}
\author{Eric\ Ramos}
\address{Department of Mathematical Sciences, Stevens Institute of Technology}
\email{eramos3@stevens.edu}

\author{Nicholas\ Wawrykow}
\address{Department of Mathematical Sciences, Vanderbilt University}
\email{nicholas.g.wawrykow@vanderbilt.edu}

\date{\today}

\subjclass[2020]{Primary 20F65, 55R80; Secondary 05C10, 05E45, 57M15, 15A36}
\keywords{graph braid group, configuration space of a graph, torsion}

\begin{document}

\begin{abstract}
The study of graph configuration spaces has flourished for the last 25 years.
A foundational result of Ko and Park implies that the first homology group of the unordered configuration space of a graph has torsion if and only if the graph is non-planar, and this torsion is always $2$-torsion. 
That result sparked a number of questions like whether odd ordered torsion could appear, if the configuration spaces of planar graphs could have any torsion in their higher homologies, and if the homology of ordered graph configuration space ever contained torsion.
We answer the first of these questions by showing that unordered graphs configuration spaces admit torsions of all orders in sufficiently high homological degree, providing an alternative exposition of a result proven recently by An. 
\end{abstract}

\maketitle

\section{Introduction}
We answer one of the major questions about torsion in the homology of graph configuration space. 
Namely, we prove all types of torsion appear in the homology of unordered graph configuration space. 
We note that this result was obtained independently and contemporaneously with the work of An \cite{an2026torsion}, though his treatment goes considerably deeper in a number of different ways. 
We encourage readers interested in these deeper threads to read that work.

We present this paper, which will remain a pre-print, as an alternative exposition on the proof of the ``any order torsion" theorem for graph configuration spaces. 
While our approach agrees with \cite{an2026torsion} in its broadest strokes, our specific presentation differs in its details.

\subsection{Graph configuration spaces and torsion in homology}
Throughout this work, a \textbf{graph} refers to any connected finite CW-complex of dimension at most $1$. 
Given a graph $G$, its \textbf{$n$-th ordered configuration space} is 
\[
\textbf{Conf}_{\textbf{n}}\textbf{(G)} := \{(x_1,\ldots,x_n) \in G^n \mid x_i \neq x_j\text{ for }i\neq j\}.
\]
Note that the $n$-th symmetric group $\mathfrak{S}_{n}$ acts on $\Conf_{n}(G)$ by permuting the labels of the points, and taking the quotient of $\Conf_{n}(G)$ by this $\mathfrak{S}_{n}$-action yields the  \textbf{$n$-th unordered configuration space} of $G$, i.e.,
\[
\textbf{UConf}_{\textbf{n}}\textbf{(G)}:=\Conf_{n}(G)/S_{n}.
\]

There has been a flurry of interest in these configuration spaces since the start of the millennium, beginning with the work of Abrams \cite{abrams2000configuration} and Ghrist \cite{Ghrist2001}.
Originally, this interest arose due to the potential application of these configuration spaces to robotics and motion planning, though soon these spaces began to be viewed as interesting objects regardless of their ``real world'' utility.
Indeed, configuration spaces are invariant under homeomorphisms---but not homotopies---of the underlying space, so the topology of $\Conf_{n}(G)$ and  $\UConf_{n}(G)$ illuminates that of $G$.
In this vein, Ko and Park proved that if $n\ge 2$, then $H_{1}\big(\UConf_{n}(G)\big)$ is torsion-free if and only if $G$ is planar; moreover, only $2$-torsion is possible here \cite[Corollary 3.6]{ko2012characteristics}.

Ko and Park's result illustrates that there exists torsion in the homology of graph configuration spaces, and that the torsion reflects back in a highly non-trivial way on the underlying graph. 
Buoyed by this, mathematicians have tried for years to find other results of its kind. 
More specifically, there are several major questions that have existed in the folklore of graph configuration spaces for at least the past decade, e.g., \cite{an2022asymptotic, chettih2018homology, hainaut2025representation, macikazek2019non, proudfoot2022, ramos2026computing}, two of which we address in this paper:

\begin{question} Can $H_{i}\big(\UConf_{n}(G)\big)$ have \emph{odd} torsion? \label{question: odd}
\end{question}

\begin{question}\label{question: whytorsion}
For $i\ge 2$, what does torsion in $H_{i}\big(\UConf_{n}(G)\big)$ imply about $G$? 
\end{question}

Despite this interest, very little has ultimately resulted from the search. In this work, we prove that all orders of torsion can appear in the homology of unordered graph configuration space, giving a \emph{positive} answer to Question~\ref{question: odd}\footnote{See An's \cite{an2026torsion} for an alternative proof of this result.}.

\begin{theorem}\label{theorem: torsion of all orders in unordered configuration space}
\thmtextunorderedtorsion
\end{theorem}

One of the primary consequences of the partly conjectural categorical graph minor program of Knudsen, Miyata, Proudfoot and the first author \cite{proudfoot2019functorial,proudfoot2022,miyata2023graph,KnudsenRamos2024} is that for any fixed $i$ the possible torsion appearing in $H_i\big(\UConf_n(G)\big)$ should be bounded by some constant depending only on $i$. 
Theorem \ref{theorem: torsion of all orders in unordered configuration space} does not violate this principal in a fairly aesthetically pleasing way: while one can find torsion of arbitrary order, the larger torsions are appearing in higher and higher homological indices. 

Question \ref{question: whytorsion} is open ended, and we can only give a partial answer to this question. 
While Theorem \ref{theorem: torsion of all orders in unordered configuration space} illustrates that the complete bipartite graphs have exotic torsion in their higher configuration spaces, direct computational evidence suggests that the torsion above 2-torsion vanishes when pushed forward into the complete graph on the same number of vertices. This illustrates that the structure of torsion above 2-torsion does not fall into a simple minor characterization as it did in Ko and Park's theorem. That being said, our computations have also never been able to find a graph whose configuration space homology is $2$-torsion free while containing a minor whose configuration spaces homology groups contain 2-torsion. In other words, it is still possible that 2-torsion-freeness is somehow special in being able to detect minors, greatly expanding the original result of Ko and Park.

With these results in mind, we give an outline of the paper and describe how we prove our main theorem.

\subsection{Outline}
We begin our paper with Section~\ref{section: preliminaries}, in which we recall the relevant definitions needed for our paper.
In particular, in Subsection~\ref{subsection: swia} we recall the definition of the \'{S}wi\k{a}tkowski complex, which we use in our proof of Theorem~\ref{theorem: torsion of all orders in unordered configuration space}. 

In Section~\ref{section: all types of unordered torsion} we prove Theorem~\ref{theorem: torsion of all orders in unordered configuration space}.
This is done in three steps.
First, in Subsection~\ref{subsection: trivial top homology} we prove Lemma~\ref{lem: top homology of UConf n K n+1 2n-1}, which shows that the top homology of $\UConf_{n}(K_{n+1, 2n-1})$ is trivial. 
This proves that the $\partial_{n}$ differential of the unordered \'{S}wi\k{a}tkowski complex of $K_{n+1, 2n-1}$ is injective.
Next, in Subsection~\ref{subsection: explicit torsion class} find an explicit $n$-torsion class in $H_{n-1}\big(\UConf_{n}(K_{n+1, 2n-1})\big)$, proving Lemma~\ref{lemma: Explicit torsion}.
Finally, in Subsection~\ref{subsection: complete computation} we prove Lemma~\ref{lemma: Matrix description}, which gives a block decomposition of $\partial_{n}$.
In this decomposition one finds the Wilson matrix $W_{n-1, n}(2n-1)$ yielding the torsion described in Theorem~\ref{theorem: torsion of all orders in unordered configuration space}.

\subsection{Acknowledgments and AI disclosure}

The authors would like to thank Byung Hee An, who arrived at Theorem \ref{theorem: torsion of all orders in unordered configuration space} independently and contemporaneously, and was kind enough to look over our work before it was made public. They would also like to send an enormous amount of gratitude to Louis Hainaut and Ben Knudsen who were in active discussions with us on the content of this paper during its early stages. 
Louis was also critical in verifying that the results obtained through our code are consistent with his own independently developed software packages.

Much of our initial exploration into the torsion question was aided by computations performed using code that was prepared by Claude Opus 5.5. Claude was also the first entity to notice our computations for the homology groups of the complete bipartite graphs $K_{n+1,2n-1}$ shared a striking resemblance to the cokernel of the Wilson matrix from the theory of finite set combinatorics \cite{Wilson1990}. After Claude made this observation, the actual proof that is presented here was completed by the authors.

Finally, all aspects of the writing of this paper were handled by the authors.

\section{Preliminaries}\label{section: preliminaries}

Working directly with graph configuration spaces is difficult as the formal definitions of ordered and unordered graph configuration space do not readily lend themselves to performing computations.
In this section we recall the definition of the \textbf{\'{S}wi\k{a}tkowski complex}, a bigraded module over the edge algebra of the graph used to model graph configuration space.
Before we recall the definitions of these complexes, we fix our conventions.

A \textbf{graph} G is a finite, connected CW complex of dimension at most $1$.
Its $1$-cells are \textbf{edges} and its $0$-cells are \textbf{vertices}.
This definition of a graph allows for \textbf{multi-edges}, i.e., a set of edges sharing the same pair of vertices, and \textbf{loops}, i.e., edges whose closure contains only one vertex.
Given a vertex $v$, a \textbf{half-edge} is a point in the pre-image of $v$ under the attaching map of an edge $e$.
Given a half-edge $h$, we write $e(h)$ for the edge containing $h$ and $v(h)$ for the vertex to which it attaches.
We write $H(v)$ for the set of half-edges incident on $v$, and we note that every edge contains exactly two half-edges.
For a graph $G$, we write $V(G)$, $E(G)$, and $H(G)$ for the sets of vertices, edges, and half-edges, respectively, and we omit the ``$G$'' when it is obvious from context.

We say that a \textbf{subgraph} is a subcomplex of some subdivision a graph $G$.
Similarly, by considering all possible \textbf{deletions} of vertices and  
\textbf{deletions} and \textbf{contractions} of edges of a graph $G$, one gets the \textbf{minors} of $G$.

With this in mind, we close by noting that perhaps the most important family of graphs for us are the \textbf{complete bipartite graphs} $K_{a,b}$.
These graphs consist of two sets of vertices $A=\{v_{1},\dots, v_{a}\}$ and $B=\{v_{a+1},\dots, v_{a+b}\}$ such that every vertex in $A$ is connected to every vertex in $B$ by a single edge.
In particular, graphs of the form $K_{1,b}$ are called \textbf{star graphs} and those of the form $K_{2, b}$ are called \textbf{theta graphs}.
Homology classes arises from these complete bipartite graphs have proven to be fundamental objects, e.g., \cite{an2022second, an2020edge, an2022asymptotic, chettih2018homology, hainaut2025representation, ko2012characteristics, Ramos2018}, and our results can be viewed as further strengthening their centrality.

With this in mind, we recall the definition of the \'{S}wi\k{a}tkowski complex.

\subsection{The \'{S}wi\k{a}tkowski complex}\label{subsection: swia}
There are two fundamental complexes used in the study of graph configuration spaces.
The first to be found was Abram's discrete cubical model \cite{abrams2000configuration}.
While incredibly useful due to its amenability to the techniques of discrete Morse theory, this complex plays little role in this work.
The second family of complexes also has cubical cells, but is more algebraic in nature.
This family was introduced by \'{S}wi\k{a}tkowski to bound the homological dimension of $\UConf_{n}(G)$ \cite{swikatkowski2001estimates}.
\'{S}wi\k{a}tkowski observed that there is a well-defined way of adding a particle to a configuration on any edge of a graph; since $H_{0}\Big(\UConf_{\bullet}\big((0,1)\big)\Big)\cong \bbZ[x]$, this can be interpreted as saying that $H_{i}\big(\UConf_{\bullet}(G)\big)$ is a $\bbZ[E]$-module.
With this in mind, we recall An, Drummond-Cole, and Knudsen's definition of the unordered \'{S}wi\k{a}tkowski complex from \cite{an2019subdivisional}:

\begin{definition}\label{def: unordered swia}
Let $G$ be a graph.
For $v\in V$, write $US(v):=\bbZ\big\langle\emptyset, v, h\in H(v)\big\rangle$.
The \textbf{unordered \'{S}wi\k{a}tkowski complex of $G$} is the $\bbZ[E]$-module
\[
\mathbf{US(G)}:=\bbZ[E]\otimes\bigotimes_{v\in V}US(v)
\]
equipped with the bigrading $|\emptyset|=(0,0)$, $|v|=|e|=(0,1)$, and $|h|=(1,1)$, and the differential $\partial(h)=v(h)-e(h)$.
\end{definition}
Note, the differential preserves the second grading, the \textbf{weight}, which corresponds to the number of particles in a configuration.
With this in mind, we say that the differential \textbf{sits} a particle at a vertex and \textbf{parks} it at an edge.
Additionally, note that in any cycle, there must be an even number of half-edges that sit their particles at the same vertex.
As such, one can get a reduced complex by considering the differences of half-edges incident on $v$.

\begin{definition}
Let $G$ be a graph.
For $v\in V$ and $h_{v}\in H(v)$ fixed, write $U\tilde{S}(v):=\bbZ\big\langle\emptyset, h-h_{v}\in H(v)\big\rangle$.
The \textbf{unordered reduced \'{S}wi\k{a}tkowski complex of $G$} is the $\bbZ[E]$-module
\[
\mathbf{U\tilde{S}(G)}:=\bbZ[E]\otimes\bigotimes_{v\in V}U\tilde{S}(v)
\]
equipped with the bigrading $|\emptyset|=(0,0)$, $|v|=|e|=(0,1)$, and $|h-h_{v}|=(1,1)$, and the differential $\partial(h-h_{b})=e(h_{v})-e(h)$.
\end{definition}

\'{S}wi\k{a}tkowski proved that $\UConf_{n}(G)$ deformation retracts onto a cube complex whose cellular chain complex is $US(G)$ \cite[Theorem 0.1]{swikatkowski2001estimates}, and An, Drummond-Cole, and Knudsen further proved that the unordered (reduced) \'{S}wi\k{a}tkowski complex recovers the homology of $\UConf_{\bullet}(G)$, i.e.,
\[
H_{i}\big(U\tilde{S}(G)\big)\cong H_{i}\big(US(G)\big)\cong  H_{i}\big(\UConf_{\bullet}(G)\big)
\]
for all $i$ \cite[Proposition 4.9]{an2019subdivisional}.

The unordered (reduced) \'{S}wi\k{a}tkowski complexes have many upsides, the main two of which are that they have a relatively simple combinatorial description and that they are small.
With this in mind, we turn to proving that torsion of all orders can be found in the homology of unordered graph configuration space.

\section{Torsion of all orders in unordered graph configuration space}\label{section: all types of unordered torsion}

In this section we prove that torsion of every order can be found in the homology of unordered graph configuration space.
We do this by computing the homology of the unordered configuration space of certain complete bipartite graphs. 
Namely, we prove

\begin{T1}
  \thmtextunorderedtorsion
\end{T1}

Our proof has three steps.
First, we study the unordered \'{S}wi\k{a}tkowski complex of $K_{n+1, 2n-1}$ to prove that $H_{n}\big(\UConf_{n}(K_{n+1, 2n-1})\big)=0$ in Lemma~\ref{lem: top homology of UConf n K n+1 2n-1}.
This shows that the top differential of the unordered \'{S}wi\k{a}tkowski complex of $\UConf_{n}(K_{n+1, 2n-1})$ is injective.
Then, we use this fact to prove Lemma~\ref{lemma: Explicit torsion}, which exhibits an explicit $n$-chain in this complex, whose boundary consists of  $n$ copies of a primitive $(n-1)$-cycle.
This shows that there is $n$-torsion in unordered configuration space, answering Question~\ref{question: odd}.
Finally, we decompose the top differential of unordered \'{S}wi\k{a}tkowski complex of $\UConf_{n}(K_{n+1, 2n-1})$ into a block matrix.
In Lemma~\ref{lemma: Matrix description}, we prove that the blocks off the main diagonal of this matrix are $0$, and that the main diagonal decomposes as a copy of the Wilson matrix $W_{n-1, n}(2n-1)$ and an identity block.
Together with a theorem of Wilson \cite[Theorem 2]{Wilson1990}, this yields Theorem~\ref{theorem: torsion of all orders in unordered configuration space}.

\subsection{$H_{n}\big(\text{UConf}_{n}(K_{n+1,2n-1})\big)=0$}\label{subsection: trivial top homology}
In this subsection, we prove that the top homology of the $n$-th unordered configuration space of certain complete bipartite graphs is trivial.
That is, we prove
\begin{lemma}\label{lem: top homology of UConf n K n+1 2n-1}
Let $n$ and $a \le b$ be natural numbers. 
If $a \le n$ or $a=n+1$ and $b \le 2n-1$, then $H_{n}\big(\UConf_{n}(K_{a,b})\big) = 0$. 
\end{lemma}

\begin{remark}
    Lemma \ref{lem: top homology of UConf n K n+1 2n-1} is actually an if and only if. 
    In other words, for any choice of the parameters $a,b$ outside of the ranges specified by the lemma, the top homology group of $\UConf_{n}(K_{a,b})$ is non-zero. 
    This was proven in \cite{an2026torsion}, though will not be necessary for anything that follows.
\end{remark}

In particular, Lemma~\ref{lem: top homology of UConf n K n+1 2n-1} proves that if $a<b$ and either $a \leq n$ or $a = n+1$ and $b \leq 2n-1$, then the top differential of the unordered \'{S}wi\k{a}tkowski complex of $\text{UConf}_{n}(K_{a,b})$ is injective.

We prove this lemma by first showing that if $a\le n$, then the collection of $n$-chains of the unordered \'{S}wi\k{a}tkowski complex of $\text{UConf}_{n}(K_{a,b})$ is not ``big enough" to contain any cycles. This will ultimately come down to the impossibility of producing an $n$-matching between sets of size $a$ and $b$ when $a < n$.
Then, we recall the definition of the Wilson matrices $W_{m,n}(r)$, and prove that $H_{n}\big(\UConf_{n}(K_{n+1,b})\big)$ embeds into the kernel of $W_{n-1, n}(b)$.
Since this matrix has trivial kernel for $b\le 2n-1$, this proves Lemma~\ref{lem: top homology of UConf n K n+1 2n-1}.

We begin by noting that if $\{v_{1}, \dots, v_{a}, v_{a+1}, \dots, v_{a+b}\}$ is a totally ordered set of vertices, then $K_{a, b}$ is the join of $A=\{v_{1}, \dots, v_{a}\}$ and $B=\{v_{a+1}, \dots, v_{a+b}\}$.
This observation will allow us to describe a generating set for the $(n,n)$-bigraded piece of the unordered \'{S}wi\k{a}tkowski complex of $K_{a,b}$.
Namely, consider all the sets of the form
\[
I=\left\{\{i_{1}, \dots, i_{k}\}, \{j_{1}, \dots, j_{k}\}, \{i'_{1},\dots, i'_{n-k}\},\{j'_{1},\dots, j'_{n-k}\}\right\},
\]
where $0\le k\le n$; $1\le i_{1}<\cdots<i_{k}\le a$, and $1\le i'_{1}<\cdots<i'_{n-k}\le a$; and the $j_{1}, \dots, j_{k}$ are distinct elements of $\{a+1,\dots, a+b\}$ and so are the $j'_{1}, \dots, j'_{n-k}$.
Then the chains of the form
\[
h_{I}:=\left(\bigotimes_{1\le m\le k}h_{i_{m}, a+j_{m}}\right)\otimes \left(\bigotimes_{1\le l\le n-k}h_{a+j'_{l},i'_{l}}\right),
\]
where $h_{s, t}$ is the half-edge originating at the vertex $v_{s}$ pointing towards the vertex $v_{t}$,
generate this part of the \'{S}wi\k{a}tkowski complex.
As such, when discussing primitive $n$-chains in the \'{S}wi\k{a}tkowski complex, we will frequently visualize them as collections of $n$ distinct half-edges, each with distinct source and target vertices.

When working with the differential of the unordered \'{S}wi\k{a}tkowski complex, one can think of it as being applied in two pieces, i.e., $\partial_{n} = \partial^{V}_{n} - \partial^{E}_{n}$,
where

\begin{multline*}
\partial^{V}_{n}\left(\left(\bigotimes_{1\le m\le k}h_{i_{m}, a+j_{m}}\right)\otimes \left(\bigotimes_{1\le l\le n-k}h_{a+j'_{l},i'_{l}}\right)\right)\\
=\sum_{s=1}^{k}\left((-1)^{s}v_{i_{s}}\otimes\left(\bigotimes_{1\le m\le k, m\neq s}h_{i_{m}, a+j_{m}}\right)\otimes \left(\bigotimes_{1\le l\le n-k}h_{a+j'_{l},i'_{l}}\right)\right)\\
+\sum_{t=1}^{n-k}\left((-1)^{k+t}v_{a+j'_{t}}\otimes\left(\bigotimes_{1\le m\le k}h_{i_{m}, a+j_{m}}\right)\otimes \left(\bigotimes_{1\le l\le n-k, l\neq t}h_{a+j'_{l},i'_{l}}\right)\right)
\end{multline*}
and

\begin{multline*}
\partial^{E}_{n}\left(\left(\bigotimes_{1\le m\le k}h_{i_{m}, a+j_{m}}\right)\otimes \left(\bigotimes_{1\le l\le n-k}h_{a+j'_{l},i'_{l}}\right)\right)\\
=\sum_{s=1}^{k}\left((-1)^{s}e_{i_{s}, a+j_{s}}\otimes\left(\bigotimes_{1\le m\le k, m\neq s}h_{i_{m}, a+j_{m}}\right)\otimes \left(\bigotimes_{1\le l\le n-k}h_{a+j'_{l},i'_{l}}\right)\right)\\
+\sum_{t=1}^{n-k}\left((-1)^{k+t}e_{i'_{t}, a+j'_{t}}\otimes\left(\bigotimes_{1\le m\le k}h_{i_{m}, a+j_{m}}\right)\otimes \left(\bigotimes_{1\le l\le n-k, l\neq t}h_{a+j'_{l},i'_{l}}\right)\right);
\end{multline*}
here $e_{s,t}$ is the edge connecting $v_{s}$ and $v_{t}$.
We will frequently refer to chains in the image of $\partial^{V}_{n}$ as having particles \textbf{sitting} on vertices, whereas chains in the image of $\partial^{E}_{n}$ having particles \textbf{parked} on edges. Because our goal is to prove a vanishing statement for $H_{n}\big(\UConf_{n}(K_{a,b})\big)$, and because the $(n,n)$-piece is necessarily the top degree piece in the $(\bullet,n)$-slice of the \'{S}wi\k{a}tkowski complex, it follows that we must compute the kernel of this differential.
We begin with the following proposition, which provides constraints on the coefficients of an $n$-cycle.

\begin{proposition}\label{prop:Two moves}
Let $\kappa=\sum_{I}c_{I}h_{I}$
be an $n$-cycle, and let $I$ be such that $c_{I}\neq 0$.
\begin{enumerate}
    \item 
    If we swap the orientation of any half-edge factor in $h_{I}$, and let $h_{I'}$ be the resulting  $n$-chain, then $c_{I'}$ and $c_{I}$ agree up to sign.

    \item
    For a fixed half-edge factor in $h_{I}$, if we replace it with another half-edge originating at the same vertex, and let $h_{I''}$ be the resulting $n$-chain, then $\sum_{I''}c_{I''}=-c_{I}$.
\end{enumerate}
\end{proposition}

\begin{proof}
Both of these statements can be derived by applying $\partial_{n} = \partial^{V}_{n} - \partial^{E}_{n}$ to $h_{I}$.

We have that
\begin{align*}
\partial_{n}\left(h_{I}\right)&=\partial^{V}_{n}\left(h_{I}\right)-\partial^{E}_{n}\left(h_{I}\right)\\
&=\sum_{s=1}^{k}\left((-1)^{s}v_{i_{s}}\otimes\left(\bigotimes_{1\le m\le k, m\neq s}h_{i_{m}, a+j_{m}}\right)\otimes \left(\bigotimes_{1\le l\le k}h_{a+j'_{l},i'_{l}}\right)\right)\\
&+\sum_{t=1}^{n-k}\left((-1)^{k+t}v_{a+j'_{t}}\otimes\left(\bigotimes_{1\le m\le k}h_{i_{m}, a+j_{m}}\right)\otimes \left(\bigotimes_{1\le l\le n-k, l\neq t}h_{a+j'_{l},i'_{l}}\right)\right)\\
&-\sum_{s=1}^{k}\left((-1)^{s}e_{i_{s}, a+j_{s}}\otimes\left(\bigotimes_{1\le m\le k, m\neq s}h_{i_{m}, a+j_{m}}\right)\otimes \left(\bigotimes_{1\le l\le k}h_{a+j'_{l},i'_{l}}\right)\right)\\
&-\sum_{t=1}^{n-k}\left((-1)^{k+t}e_{i'_{t}, a+j'_{t}}\otimes\left(\bigotimes_{1\le m\le k}h_{i_{m}, a+j_{m}}\right)\otimes \left(\bigotimes_{1\le l\le n-k, l\neq t}h_{a+j'_{l},i'_{l}}\right)\right).
\end{align*}
Focusing on $\partial^{E}_{n}\left(h_{I}\right)$, note that because $\partial \kappa = 0$, the term
\[
(-1)^{s}e_{i_{s}, a+j_{s}}\otimes\left(\bigotimes_{1\le m\le k, m\neq s}h_{i_{m}, a+j_{m}}\right)\otimes \left(\bigotimes_{1\le l\le k}h_{a+j'_{l},i'_{l}}\right)
\]
must cancel with something. 
The only possible term that can create this cancellation would come from the same collection of half-edges, except with $h_{i_{s}, a+j_{s}}$ replaced with $h_{a+j_{s}, i_{s}}$, the half-edge on the same edge but pointed in the opposite direction. 
We observe that such a term only makes sense provided that the half-edge pointing in the opposite direction does not share its originating vertex with a different half-edge in the collection. 
This shows the first statement above.

For the second statement, one applies similar argument by using the $\partial^{V}_{n}$ part of  $\partial_{n}$.
\end{proof}

\begin{remark}
    The possible sign change in the first move of Proposition \ref{prop:Two moves} is easy to describe, though it is not quite as simple as a direct negation. 
    This relation ultimately arose from an application by the differential, so the sign is a combination both of the fact that the two necessary terms must cancel, as well as the fact that $\partial_n$ has its own intrinsic signs. 
    If $h_I$ is a standard $n$-chain appearing in a cycle element $\kappa$, and $h$ is one half-edge factor of this chain from the $A$ vertex $v_i$ to the $B$ vertex $v_{a+j}$, then the effect of flipping this half-edge picks up a sign of $(-1)^{(\text{$\#$ $A$ sources bigger than $v_i$ + $\#$ $B$ sources less than $v_{a+j}$})+1}$.
\end{remark}

We use Proposition~\ref{prop:Two moves} to prove the following proposition, which is arguably the key insight that makes most of our theory work. 
It says that the kernel elements of the top-degree \'{S}wi\k{a}tkowski differential satisfy extremely restrictive combinatorics. 

\begin{proposition}\label{prop: Matching}
If $h_{I}$ appears with non-zero coefficient in $\kappa$, then the collection of edges appearing in the half-edges of $h_{I}$ must form a matching on $K_{a,b}$.
\end{proposition}

\begin{proof}
Proposition~\ref{prop:Two moves} shows that in any term of $\kappa$, the associated collection of half-edges cannot have one half-edge point at the source of another.
Moreover, it cannot have two half-edges pointing at the same vertex. 
This is because if such a term did exist, we could apply the Proposition~\ref{prop:Two moves} to conclude that the term with one of these two half-edges flipped must also occur. 
This new collection violates our condition that no half-edge point at the source of another. 
Noting that it is impossible in our setting for two half-edges to have identical sources, we are forced to conclude that every term with non-zero coefficient in $\kappa$ must come from a matching.
\end{proof}

As a corollary, we see that the $n$-th boundary map in the unordered \'{S}wi\k{a}tkowski complex of $\UConf_{n}(K_{a,b})$ is injective if $a\le n$.

\begin{proposition}\label{prop: injective boundary}
If $a \leq n$, then the map $\partial_n$ of the unordered \'{S}wi\k{a}tkowski complex of $\UConf_{n}(K_{a,b})$ is injective. 
In particular, $H_{n}\big(\UConf_n(K_{a,b})\big) = 0$
\end{proposition}

\begin{proof}
Proposition~\ref{prop: Matching} tells us that in any kernel element of $\partial_n$, every term that appears is a matching consisting of $n$ edges. 
If $a < n$ this is impossible, so the kernel must be trivial.

If $a = n$, then according to Proposition~\ref{prop:Two moves} we may assume that any kernel element $\kappa$ has a term with a half-edge pointing from $B=\{v_{n+1},\dots, v_{n+b}\}$ to $A=\{v_{1},\dots, v_{n}\}$. 
Applying the second clause in Proposition~ \ref{prop:Two moves}, we would need to have a different term for which this half-edge is pointed at a different vertex in $A$. 
Because the vertices of $A$ are saturated, this is impossible.
\end{proof}

The above proposition proves that the top homology group of $\UConf_n(K_{a,b})$ vanishes if $a$ is too small. 
As we saw, this is because the combinatorics of the $n$-chains always demand that kernel elements of $\partial_{n}$ encode impossible sets of $n$-matchings on the underlying $K_{a,b}$ when $a \le n$. 
The case where $a = n+1$ is significantly more subtle, and this is the point where we begin seeing shades of the \textbf{Wilson Matrices}.

\begin{definition}\label{def: Wilson}
For integers $0 \le m \le n \le r$, the \textbf{Wilson Matrix} $W = W_{m,n}(r)$ is defined as follows. 
The columns of $W$ are labeled by the subsets of $[r]$ with $n$ elements, whereas the rows are labeled by subsets of $[r]$ with $m$ elements. 
Each entry of $W$ is either 0 or 1, depending on whether that row is a subset of the corresponding column.
\end{definition}

These set inclusion matrices were studied by Wilson in his seminal work \cite{Wilson1990}.
Importantly for us, the kernel and cokernel of this matrix are known:

\begin{theorem}[Theorem 2, \cite{Wilson1990}]\label{thm: Wilson}
Let $s_{1}=\min\{m,r-n\}$ and $s_{2}=\min\{n,r-m\}$. 
Then $W_{m,n}(r)$ is equivalent to a diagonal matrix with entries $\binom{s_{2}-i}{n-m}$ appearing with multiplicity $\binom{r}{i}-\binom{r}{i-1}$ for $i \in \{0,\ldots,s_1\}$.
In particular:
\begin{enumerate}
    \item The rank of $W_{m,n}(r)$ is precisely $\binom{r}{s_{1}} = \min\left\{\binom{r}{n},\binom{r}{m}\right\}$.
    
    \item The kernel of $W_{m,n}(r)$ has rank equal to $\binom{r}{n} - \binom{r}{s_{1}}$. 
    Consequently, the Wilson matrix is injective whenever $m \geq r-n$.\label{kernel of wilson formula}
    
    \item The cokernel of $W_{m,n}(r)$ is comprised of a free part with rank $\binom{r}{m}-\binom{r}{s_{1}}$ along with a torsion part given by
    \[\bigoplus_{i=0}^{s_1}\left(\bbZ/\binom{s_2-i}{n-m}\bbZ\right)^{\binom{r}{i}-\binom{r}{i-1}}.
    \]
\end{enumerate}
\end{theorem}

\begin{remark}
In the original work of Wilson \cite{Wilson1990}, the above theorem is proven with a lower bound on the permitted values of $r$. 
The version we have written here, which is fairly commonly used in the literature, can be derived from the bounded version through a clever combinatorial manipulation. 
Namely, if you replace the Wilson Matrix with the matrix obtained by taking the complements of all sets, then what you end up with is a transpose of a smaller Wilson matrix for which the original value of $r$ is now large enough for. 
This transposing action does not change the Smith decomposition, so applying Wilson's theorem is valid. 
The version above uses minimums in its arguments exactly to combine the original Wilson's theorem with the version of the theorem where $r$ does not have a specific lower bound other than the definitional $m \leq  n \leq r$.
\end{remark}

The similarities between $H_{n-1}\big(\UConf_{n}(K_{n+1, 2n-1})\big)$ and the Wilson matrix $W_{n-1,n}(2n-1)$ are immediate upon comparison of Theorems~\ref{theorem: torsion of all orders in unordered configuration space} and \ref{thm: Wilson}.
In Subsection~\ref{subsection: complete computation} we will make this connection precise; at the moment, we focus on the kernel of the matrix, and prove that $H_{n}\big(\UConf_{n}(K_{n+1, b})\big)$ embeds in it as long as $b$ is large enough.
This will yield Lemma~\ref{lem: top homology of UConf n K n+1 2n-1}.

To prove that $H_{n}\big(\UConf_{n}(K_{n+1, b})\big)$ embeds into the kernel of the Wilson matrix $W_{n-1, n}(b)$, we make use of the matching provided by Proposition~\ref{prop:Two moves}.
In particular, all $n$-chains appearing non-trivially in the $n$-cycles can be thought of as directed matchings. 
With this in mind, we have the following very useful distinguished class of $n$-chains.

\begin{definition}\label{def:standard matching}
     Given a subset $S \subseteq B$ of size $n$, we define the \textbf{standard matching of $S$} as the unique directed matching $St(S)$ with all of the following properties:
    \begin{enumerate}
        \item all edges of $St(S)$ are directed from $A$ to $B$;
        \item vertices that are saturated in $B$ are precisely those in $S$;
        \item the partner of any saturated $v_{n+1+j_{m}}$ is the vertex $v_{m}$.
    \end{enumerate}
    We will think of $St(S)$ and the $n$-chain induced by the matching interchangeably going forward.
\end{definition}

Our first result will say that on any cycle, the coefficients in front of the standard matchings must determine all other coefficients.

\begin{proposition}\label{prop:Sign lemma}
    Let $S \subseteq B$ be a subset of size $n$ and let $\kappa\in H_{n}\big(\UConf_{n}(K_{n+1, b})\big)$.
    For any two directed matchings $\mu,\mu'$ whose every edge points from $A$ to $B$ and whose $B$-saturated vertices are the vertices in $S$ one has,
    \[
    (-1)^{A(\mu)}\kappa_\mu = (-1)^{A(\mu')}\kappa_{\mu'},
    \]
    where $\kappa_{\mu}$ and $\kappa_{\mu'}$ are the coefficients of $\mu$ and $\mu'$ in $\kappa$ and $A(\mu)$ is the index of the unique vertex in $A$ that is not saturated by $\mu$.
\end{proposition}

\begin{proof}
    We fix the cycle $\kappa$ and let $\mu$ be any directed matching whose every edge goes from $A$ to $B$. 
    Write $S \subseteq B$ for the vertices on the $B$ side saturated by $\mu$ and let $x = v_{A(\mu)}$ be the unique $\mu$-unsaturated vertex of $A$. 
    Fix any vertex $w \in S$ and let $y$ be its matching partner in $A$, and let $\mu'$ to denote the directed matching obtained from $\mu$ by replacing the original half-edge from $y$ to $w$ with the half-edge from $x$ to $w$. 
    Thought of in terms of the two moves of Proposition \ref{prop:Two moves}, we have created $\mu'$ by starting with $\mu$ and first flipping the half-edge from $y$ to $w$, then exchanging the half-edge from $w$ to $y$ with the half-edge from $w$ to $x$, and then flipping the half-edge from $w$ to $x$.

    A key aspect of this particular proof is that because we are looking at matchings of size $n$, and $A$ has exactly $n+1$ vertices, the second rule of Proposition~\ref{prop:Two moves} is quite a bit stronger. 
    In this case, it says that if you have a matching with an edge pointing toward $A$, then that same matching with this edge replaced with the edge pointing toward the unique unsaturated vertex in $A$ must also appear in your cycle with coefficient exactly offset by a sign.  

    Our first goal will be to understand how the signs of $\kappa_\mu$ and $\kappa_{\mu'}$ differ. To start, the action that happened in the middle when the two edges are exchanged precisely creates a sign of $-1$, as this particular move does not interact with the sign in the differential $\partial_n$. On the other hand, the flip of the half-edge from $y$ to $w$ must cross all vertices in $A$ ahead of $y$ and all vertices of $B$ before $w$, and the flip of the half-edge from $w$ to $x$ must cross the $B$ vertices before $w$ and the $A$ vertices ahead of $x$. Thus, the total sign accumulated from this is given by the difference between the positions of $x = v_{A(\mu)}$ and $y = v_{A(\mu')}$. In particular,
    \[
    \kappa_{\mu} = (-1)^{v_{A(\mu)}-v_{A(\mu')}}\kappa_{\mu'}.
    \]
    Put another way,
    \[
    (-1)^{v_{A(\mu)}}\kappa_{\mu} = (-1)^{v_{A(\mu')}}\kappa_{\mu'}.
    \]
    It is a simple combinatorial exercise to see that every directed matching with a fixed choice of $B$-side $S$, and with every half-edge point from $A$ to $B$, can be obtained from any other by a sequence of the above moves, and so we are done.
\end{proof}

The most important takeaway from Proposition \ref{prop:Sign lemma} is that the sign in front of the ``universal" coefficient associated to a choice of $S \subseteq B$ only depends on the position of the unsaturated vertex of your matching into $S$. Therefore, for instance, if $\mu$ is any matching from $A$ to $B$ with $B$ side equal to $S$, then for any cycle $\kappa$ one can easily compute
\[
\kappa_\mu = (-1)^{(n+1)-A(\mu)}\kappa_{St(S)}
\]

With this in hand, we formally connect the top homology of $\UConf_n(K_{n+1,b})$ and the Wilson matrices.

\begin{proposition} \label{prop: Wilson kernel}
If $b \geq n+1$, then $H_n\big(\UConf_n(K_{n+1,b})\big)$ embeds into the kernel of the matrix $W_{n-1,n}(b)$.  
\end{proposition}

\begin{proof}
    For this proof, we view the domain of $W_{n-1,n}(b)$ to be the free group $\bbZ^{\binom{b}{n}}$ whose basis vectors are indexed by subsets of $[b]$ with size $n$. 
    By Proposition~\ref{prop: Matching}, a generic element $\kappa$ in $H_{n}\big(\UConf_{n}(K_{n+1,b})\big)$ can be viewed as a linear combination of directed matchings on the graph $K_{n+1,b}$, satisfying the two moves of Proposition~\ref{prop:Two moves}. 
    Note that, because of these two moves, if two directed matchings only disagree by the directions of the edges involved, then their coefficients in $\kappa$ agree up to sign.

    We now construct a map 
    \[
    \theta:H_{n}\big(\UConf_n(K_{n+1,b})\big) \rightarrow \ker\big(W_{n-1,n}(b)\big)
    \]
    by setting $\theta(\kappa)$ to be the vector in $\bbZ^{\binom{b}{n}}$ whose $S$-coordinate equals $\kappa_{St(S)}$, the coefficient of $St(S)$ in $\kappa$. 
    To complete the proof it now suffices to show that
    \begin{enumerate}
        \item $\theta$ is well-defined in that its image is in $\ker\big(W_{n-1,n}(b)\big)$, and
        \item $\theta$ is injective.
    \end{enumerate}
    
    The second of these claims is immediate. 
    If there were some cycle $\kappa$ for which $\kappa_{St(S)} = 0$ for every standard matching, then Proposition \ref{prop:Sign lemma} and Proposition \ref{prop:Two moves} would imply that $\kappa$ must be zero everywhere
    
    Therefore, it remains to show that the image of $\theta$ lands inside of the Wilson kernel. 
    Let $T$ be any $n-1$ element subset of $B$. We will show that the coefficient of $T$ in the product $W_{n-1,n}(b) \cdot \theta(\kappa)$ is equal to zero. 
    That is,
    
    \[
        \sum_{S}\big(W_{n-1,n}(b)\big)_{T,S}\cdot \kappa_{St(S)} = \sum_{v \notin T}\kappa_{St\big(T \cup\{v\}\big)} = 0.
    \]
    
    To see why this is zero, for fixed $T$ we first image the partial directed matching for which the smallest vertex of $A$ matches to the smallest vertex of $T$ and so on. The vertex $v_n$ of $A$ is then matched to the vertex $v$ as it is being iterated in the above sum. This seems like it should essentially be (up to a sign of $(-1)^n$) the sum of coefficients after applying the sitting differential $\partial_n^V$ applied to the cycle $\kappa$, where we have collected all terms with a $v_n$ and all other half-edges arranged in the standard way matching into the set $T$. If this were the case the sum is necessarily 0 because $\kappa$ is a cycle. However, this is not exactly the case because if the vertex $v$ is smaller than any vertex in $T$ then the matching you get by including the edge from $v_n$ to $v$ is not a standard matching. The key point, however, is that whatever this matching is the unique unsaturated vertex of $A$ is still $v_{n+1}$ and therefore its coefficient agrees with the coefficient of the standard matching with the same $B$ side by Proposition \ref{prop:Sign lemma}. This implies that the sum is actually 0 as required.
\end{proof}

Together, Propositions~\ref{prop: injective boundary} and \ref{prop: Wilson kernel} along with Theorem~\ref{thm: Wilson} prove Lemma~\ref{lem: top homology of UConf n K n+1 2n-1}.

\begin{proof}[Proof of Lemma~\ref{lem: top homology of UConf n K n+1 2n-1}]
If $a\le n$, then $H_{n}\big(\UConf_{n}(K_{a,b})\big)=0$ by Proposition~\ref{prop: injective boundary}.
If $a=n+1$ and $b\le2n-1$, then Theorem~\ref{thm: Wilson} proves that the kernel of $W_{n-1,n}(b)$ is trivial.
Since $H_{n}\big(\UConf_{n}(K_{n+1,b})\big)$ embeds into this kernel by Proposition~\ref{prop: Wilson kernel}, it follows that $H_{n}\big(\UConf_{n}(K_{n+1,b})\big)=0$ for $n+1< b\le 2n-1$ as desired.
\end{proof}

Having proven that $H_{n}\big(\UConf_{n}(K_{n+1,2n-1})\big)=0$ and therefore that $\partial_{n}$ is injective, we turn to constructing explicit generators of the $n$-torsion classes in $H_{n-1}\big(\UConf_{n}(K_{n+1,2n-1})\big)$.

\subsection{Constructing an explicit torsion class}\label{subsection: explicit torsion class}

In this subsection we exhibit the existence of an $n$-torsion class $\tau$ in $H_{n-1}\big(\UConf_{n}(K_{n+1,2n-1})\big)$.
That is, we prove

\begin{lemma}\label{lemma: Explicit torsion}
There is a non-trivial class $\tau\in H_{n-1}\big(\UConf_{n}(K_{n+1,2n-1})\big)$ such that $n\tau=0$.
\end{lemma}

By Lemma~\ref{lem: top homology of UConf n K n+1 2n-1} we have that $H_{n}(\UConf_{n}(K_{n+1,b})\big) = 0$ for $b\le 2n-1$, so finding an $n$-torsion class in $H_{n-1}\big(\UConf_n(K_{n+1,b})\big)$ is equivalent to finding a non-trivial $n$-chain $\gamma$ in the \'{S}wi\k{a}tkowski complex of $\UConf_{n}(K_{n+1,b})$ such that there is an $(n-1)$-chain $\tau$ satisfying
\[
\partial_n(\gamma) = n\tau.
\]

For the entirety of this section we fix $n$ and $b \geq n+1$. 
We will be focusing our attention on the configuration spaces $\UConf_{n}(K_{n+1,b})$. 
Note that these are precisely those spaces that we focused on in the previous subsection, though for right now we will not restrict $b \leq 2n-1$.

As was the case in Subsection~\ref{subsection: trivial top homology}, directed matchings on $K_{n+1, b}=A*B=\{v_{1},\dots, v_{n+1}\}*\{v_{n+2},\dots, v_{n+1+b}\}$ play a vital role in this subsection.
Given any directed matching $\mu$ on $K_{n+1,b}$, one obtains a natural permutation $\sigma_\mu$ of $A = \{v_{1},\dots, v_{n+1}\}$ in three steps as follows:
\begin{enumerate}
    \item write the labels of those vertices of $A$ that appear as a source of a half-edge in increasing order;
    \item write the labels of the heads of half-edges originating from $B$ in increasing order of their $B$ sources;
    \item finish the permutation by adding the final vertex of $A$ that has not been written down yet.
\end{enumerate}
The above procedure produces a permutation of $A$ in ``single line" notation. 
With this we set,
\[
\gamma := \sum_{\mu}\sgn_{\mu}(A)\cdot\sgn(\sigma_{\mu})\cdot h_{\mu},
\]
where $\sgn_\mu(A)$ is 1 or $-1$ depending on whether the number of elements of $A$ that are sources of half-edges in $\mu$ is even or odd, respectively, and $h_{\mu}$ is the product of $n$ half-edges corresponding to the directed matching.
We will show that $\gamma$ is a non-trivial $n$-chain, whose boundary is $n$-copies of the same $(n-1)$-chain.
We begin by showing that $\partial_{n}(\gamma)$ is entirely determined by the sitting part $\partial^{V}_{n}$ of the \'{S}wi\k{a}tkowski differential $\partial_{n}$.

\begin{proposition}\label{prop: no parking}
The $n$-chain $\gamma$ is annihilated by the parking portion of the \'{S}wi\k{a}tkowski differential, i.e., $\partial^{E}_{n}(\gamma)=0$.
\end{proposition}

\begin{proof}
For any directed matching $\mu$, set $\mu'$ to be the directed matching with exactly one half-edge $h$ flipped. 
Let $e(h)$ be the edge $e_{i,j}$ between $v_{i} \in A$ and $v_{j} \in B$. 
The parking terms containing the edge $e_{i,j}$ arising from $\mu$ and $\mu'$ after applying the differential can only differ by a sign, and this sign difference is determined by three things:
    \begin{enumerate}
        \item the number of half-edges sourced in $A$, 
        \item the differences in the signs of $\sigma_\mu$ and $\sigma_{\mu'}$, and 
        \item The sign inherent to the conventions of the differential itself.
    \end{enumerate}

Note that for (1), in the cases of $\mu$ and $\mu'$, the total number of $A$ sources exactly differs by 1 and so this factor always contributes a $-1$.
Next, we consider (2) and (3).
Assume without loss of generality that the directed matching $\mu$ contains the half-edge $h_{i,j}$ starting at $v_{i}$ and pointing to $v_{j}$. 
Then the difference between the word $\sigma_\mu$ and $\sigma_{\mu'}$ amounts to moving the label $i$ past all of the $A$-labels larger than it, followed by moving it past all of the $B$-labels smaller than $j$.
Thus, the sign difference in the resulting permutations $\sigma_{\mu}$ and $\sigma_{\mu'}$ is a $-1$ to the number of terms that $v_{i}$ needs to pass. 
This precisely describes how the sign inherent to the differential is being altered by the flip of the half-edge from $v_{i}$ to $v_{j}$. In particular, the second and third factors above always exactly cancel, and one is only left with the first factor which always contributes $-1$.
It follows that
\[
\partial^{E}_{n}\left(\sgn_{\mu}(A)\cdot\sgn(\sigma_{\mu})\cdot h_{\mu}\right)+\partial^{E}_{n}\left(\sgn_{\mu'}(A)\cdot\sgn(\sigma_{\mu'})\cdot h_{\mu'}\right)=0.
\]
As the directed matching come in pairs, $\partial^{E}_{n}(\gamma)=0$ as desired.
\end{proof}

The above proposition tells us that computing $\partial_{n}(\gamma)$ entirely amounts to understanding the sitting portion of the differential, $\partial^{V}_{n}$. 
Our next proposition will tell us that the contributions coming from the vertices of $B$ ultimately cancel out.
This will show that $\partial_{n}(\gamma)$ is determined entirely by directed matchings where every edge originates from the $A$ side of $K_{n+1, b}$.
In a subsequent proposition, we will show that the combinatorics of such edges are especially nice.

\begin{proposition} \label{prop: No B terms}
Among all non-trivial terms appearing in $\partial^{V}_{n}(\gamma)$, none have a vertex of $B$ as a factor.
\end{proposition}

\begin{proof}
Fix a directed matching $\mu$, and assume that $\mu$ has some half-edge directed from a vertex in  $B$ to a vertex in  $A$.
That is, $\mu$ corresponds to a set of the form 
\[
\mu=\left\{\{i_{1}, \dots, i_{k}\}, \{j_{1}, \dots, j_{k}\}, \{i'_{1},\dots, i'_{n-k}\},\{j'_{1},\dots, j'_{n-k}\}\right\},
\]
where $k<n$.
For any $1\le l\le n-k$, there exists a different directed matching $\mu'$, which replaces the half-edge from $v_{a+j'_{l}}$ to $v_{i'_{l}}$ with the half-edge from $v_{a+j'_{l}}$ to whichever vertex of $A$ was unsaturated by $\mu$, while agreeing with $\mu$ on every other half-edge.
Writing $v_{i'}$ for the $\mu$-unsaturated vertex of $A$, we have that
\[
\mu'=\left\{\{i_{1}, \dots, i_{k}\}, \{j_{1}, \dots, j_{k}\},\{i'\}\cup \{i'_{1},\dots,\widehat{i'_{l}},\dots, i'_{n-k}\},\{j'_{1},\dots, j'_{n-k}\}\right\},
\]

Up to sign, the $(n-1)$-chains $\partial^{V}_{n}(h_\mu)$ and $\partial^{V}_{n}(h_{\mu'})$ 
both share
\[
v_{a+j'_{t}}\otimes\left(\bigotimes_{1\le m\le k}h_{i_{m}, a+j_{m}}\right)\otimes \left(\bigotimes_{1\le l\le n-k, l\neq t}h_{a+j'_{l},i'_{l}}\right)
\] 
as a summand.
As it pertains to $\gamma$, however, the signs of these terms will differ exactly because of the sign of their associated permutations. 
In other words, in contrast to the previous proof, the number of sources in $A$ is unchanged, and the inherent sign of the differential is unchanged. 
The permutations, however, will differ exactly by swapping the original unsaturated vertex $v_{i'}$ with $v_{i'_{l}}$. 
This leads to the desired cancellation.
\end{proof}

Finally, we show that the remaining terms of $\partial^{V}_{n}(\gamma)$, e.g., those coming from directed matchings with all edges originating from $A$, can be factored in a nice way.

\begin{proposition}\label{prop: Explicit torsion}
The terms of 
\[
\partial_{n}(\gamma)=\partial_{n}^{V}\left(\sum_{\mu}\sgn_{\mu}(A)\cdot\sgn(\sigma_{\mu})\cdot h_{\mu}\right)
\]
can be grouped together so that each group has a coefficient of $\pm(b-n+1)$. 
In particular, if $b = 2n-1$, then $\partial_{n}(\gamma)$ is divisible by $n$.
\end{proposition}

\begin{proof}
The proof here is nearly identical to that of Proposition~\ref{prop: No B terms}, and it spotlights the difference in behavior between $A$ and $B$ vertices.

Given a directed matching $\mu$, by Proposition~\ref{prop: No B terms}, we may assume that it contains a half-edge originating in $A$ and pointing towards $B$, i.e., it is of the form
\[
\mu=\left\{\{i_{1}, \dots, i_{k}\}, \{j_{1}, \dots, j_{k}\}, \{i'_{1},\dots, i'_{n-k}\},\{j'_{1},\dots, j'_{n-k}\}\right\},
\]
where $0<k$.
Let this be the half-edge $h_{i_{s}, a+j_{s}}$, and write $\mu(s)$ for $a+j_{s}$.
There are $b-n$ alternative directed matchings $\mu_{1},\dots, \mu_{b-n}$ that replace this half-edge from $v_{i_{s}}$ to $v_{\mu(s)}$ with the half-edge $h_{i_{s}, \mu_{j}(s)}$, where $v_{\mu_{j}(s)}$ is one of the $\mu$-unsaturated vertices in $V$, while keeping the other half-edges in $\mu$ the same.
Taking $\partial^{V}_{n}(\mu), \partial^{V}_{n}(\mu_{1}),\dots, \partial^{V}_{b-n}(\mu_{1})$, we see that each contains a term of the form
\[
(-1)^{s}v_{i_{s}}\otimes\left(\bigotimes_{1\le m\le k, m\neq s}h_{i_{m}, a+j_{m}}\right)\otimes \left(\bigotimes_{1\le l\le k}h_{a+j'_{l},i'_{l}}\right)
\]
Importantly, unlike the previous two proofs, making any one of the changes from $\mu$ to $\mu_i'$ has absolutely no impact on the signs involved.
Since there are $b-n+1$ of these terms and they all appear with the same sign, the proposition holds. 
\end{proof}

As an immediate corollary, we get Lemma~\ref{lemma: Explicit torsion}.

\begin{proof}[Proof of Lemma~\ref{lemma: Explicit torsion}]
Lemma~\ref{lem: top homology of UConf n K n+1 2n-1} tells us that $H_{n}\big(\UConf_{n}(K_{n+1, 2n-1})\big)=0$, so it follows that the \'{S}wi\k{a}tkowski differential $\partial_{n}$ is injective.
By Proposition~\ref{prop: Explicit torsion} we have that $\partial_{n}(\gamma)$ is $n$-copies of an $(n-1)$-cycle $\tau$.
Moreover $\gamma$ is primitive since it has coefficients $\pm1$, implying that $\tau$ only appears as a multiple of $n$ times the image of an $n$-chain under $\partial_{n}$, completing the proof.
\end{proof}

\begin{remark}\label{remark: here it is}
In fact, the results of this section shows that for any $b \leq 2n-1$, the class $\frac{1}{b-n+1}\partial\gamma$ represents a torsion $(n-1)$-cycle in $H_{n-1}\big(\UConf_n(K_{n+1,b})\big)$ of order $b-n+1$.
\end{remark}

Thus, we have shown that for all integers $n\ge 2$, there is a graph $G$ and integers $i,m\ge 0$ such that $H_{i}\big(\UConf_{m}(G)\big)$ has $n$-torsion, answering Question~\ref{question: odd}.
In the next subsection, we study the location of this torsion in more detail and prove Theorem~\ref{theorem: torsion of all orders in unordered configuration space}.

\subsection{The complete computation of $H_{n-1}\big(\text{UConf}_n(K_{n+1,b})\big)$ and the Wilson Matrix}\label{subsection: complete computation}

The previous two subsections have proven the presence of exotic torsion in the homology groups $H_{n-1}\big(\UConf_n(K_{n+1,b})\big)$.
In this subsection we complete the proof of Theorem~\ref{theorem: torsion of all orders in unordered configuration space}, relying on the observation of Subsection~\ref{subsection: trivial top homology} that $\ker(\partial_n)$ is connected to Wilson matrix.
In this subsection we further this connection and prove
\begin{lemma}\label{lemma: Matrix description}
For $b\ge n+1$, the differential $\partial_{n}$ of the weight $n$ slice of the unordered \'{S}wi\k{a}tkowski complex of $K_{n+1, b}$ can be written as a block matrix of the form
    \[
    \partial_n = \begin{pmatrix} I & 0\\ 0 & W_{n-1,n}(b)\\ 0 & 0 \end{pmatrix}.
    \]
\end{lemma}
This lemma and Wilson's description of $W_{n-1,n}(b)$, see Theorem~\ref{thm: Wilson}, yield Theorem~\ref{theorem: torsion of all orders in unordered configuration space} as an immediate corollary.

We prove Lemma~\ref{lemma: Matrix description} by constructing bases for the $n$-chains and $(n-1)$-chains of the unordered \'{S}wi\k{a}tkowski complex of $K_{n+1, b}$ that makes an explicit description of $\partial_{n}$ more apparent. 
These bases are motivated both by our explicit torsion element from the previous subsection, as well as the way that we embedded the kernel of $\partial_{n}$ into the Wilson kernel in Subsection~\ref{subsection: trivial top homology}. 
We will see through a collection of propositions that, in some sense, all of the work done to this point has been done in these bases implicitly.
We begin by defining preliminary bases for these parts of the \'{S}wi\k{a}tkowski complex, that will allow us to describe our desired bases.

\begin{definition}
Write $US(K_{n+1,b})_{n}$ and $US(K_{n+1,b})_{n-1}$ for the $n$-chains and $(n-1)$-chains of the unordered \'{S}wi\k{a}tkowski complex for $K_{n+1,b}$. 
By the \textbf{standard bases} we mean the usual collections of pure tensors given in the definition of the \'{S}wi\k{a}tkowski complex; see Definition~\ref{def: unordered swia}. 
For a standard basis vector of $US(K_{n+1,b})_{n}$, we say that the vector is a \textbf{matching configuration} if its half-edge factors form a directed matching on $K_{n+1,b}$. 
For a standard basis vector of $US(K_{n+1,b})_{n-1}$, we say it is a matching configuration if its half-edges factors form a directed matching, irrespective of the final edge or vertex factor. 
If a basis vector is not a matching configuration, then we refer to it as \textbf{degenerate}. 
For both $US(K_{n+1,b})_{n}$ and $US(K_{n+1,b})_{n-1}$, we say that a standard basis vector is \textbf{supported on $T \subseteq A \cup B$} if all vertices and sources of half-edges appearing in it appear in $T$.
\end{definition}

Given any subset $S \subseteq B$ of size $n$, a matching between $A$ and $B$ with $n$ edges whose $B$-saturated vertices are precisely $S$ is determined by a bijection $\sigma:S \cup \{\star\} \rightarrow A$, where we imagine $\star$ as mapping to the unsaturated vertex of $A$.
For each such bijection $\sigma$, we define an element $\eta_{\sigma}$ of $US(K_{n+1,b})_{n}$ by setting
\[
\eta_{\sigma} := \left(h_{j_{1},\sigma(j_{1})}-h_{ \sigma(j_{1}), j_{1}}\right)\otimes \dots \otimes \left(h_{j_{n}, \sigma(j_{n})}-h_{\sigma(j_{n}), j_{n}}\right),
\]
where $n+1\le j_{1}<\cdots< j_{1}\le n+1+b$, and $e_{\sigma(j_{1}),j_{1}}, \dots, e_{\sigma(j_{n}),j_{n}}$ are the edges of the matching determined by $\sigma$.
We use these $\eta_{\sigma}$ to define the $n$-chain
\[
\gamma_{S} := \sum_{\sigma} \sgn(\sigma)\eta_{\sigma}. \label{eqn: Gamma}
\]

Our first pair of propositions tells us that the $\gamma_{S}$ are well-behaved under $\partial_{n}$ and that they are closely related to the cycle $\gamma$ defined in Subsection~\ref{subsection: explicit torsion class}.
Later, we will use to build a basis for $US(K_{n+1,b})_{n}$.

\begin{proposition}\label{prop: no edge factors in gammas}
For any subset $S \subseteq B$ of size $n$, the standard $(n-1)$-chains appearing in $\partial_{n}(\gamma_{S})$ do not have edges as tensor factors.
\end{proposition}

\begin{proof}
This is immediate from the definition.
\end{proof}

The similarities between the $\gamma_{S}$ and  the element $\gamma$ constructed during our search for the explicit torsion class in the previous subsection are not coincidental, and the next proposition relates the two.

\begin{proposition}\label{prop: gamma sum of gammas}
Let $\gamma$ be the $n$-chain constructed in Subsection~\ref{subsection: explicit torsion class}, then 
\[
\gamma = \sum_{S \subseteq B, |S| = n} \gamma_S.
\]
\end{proposition}

\begin{proof}
    This is a standard computation using the definitions of the terms involved. 
    We leave the details to the reader.
\end{proof}

Having written $\gamma$ in terms of the $\gamma_S$, we would next like to construct something analogous with $(n-1)$-chains. 
Let $T = \{v_{t_{1}},\dots, v_{t_{n-1}}\} \subseteq B$ be a subset of size $n-1$. 
Then any injection $\tau:T \hookrightarrow A$ can be used to determine an $(n-1)$-chain as follows. 
Note that there must be exactly two vertices of $A$ that are not in the image of $\tau$. 
Let these two elements be $v_{i_{1}}$ and $v_{i_{2}}$, and define a permutation $\sigma_\tau$ on $A$ by setting,
\[
\sigma_\tau = \big(\tau(t_1)\, \cdots \,\tau(t_{n-1})\, i_{1} \, i_{2}\big),
\]
in single line permutation notation. 
Then we can define an $(n-1)$-chain:
\[
\zeta_{T} := \sum_{\tau}\sgn(\sigma_\tau)\left(\left(v_{i_{1}}-v_{i_{2}}\right)\otimes\bigotimes^{n-1}_{j=1}\left(h_{t_{j},\tau(t_{j})}-h_{\tau(t_{j}),t_{j}}\right) \right). \label{eqn: Y class}
\]
\begin{remark}
If $|B|=n-1$, the underlying graph is $K_{n+1, n-1}$, and there is only one $\zeta_{T}$, namely, $\zeta_{B}$.
In this simpler setting, the next propositions proves that $\zeta_{T}$ is an $(n-1)$-cycle; in fact, if $n=2$, it is the star class, and if $n=3$, it is the theta class.
In general, one check that this class spans a $1$-dimensional subspace of $H_{n-1}\big(\UConf_{n}(K_{n+1, n-1})\big)$.
Moreover, this subspace is isomorphic to the alternating $\mathfrak{S}_{n}$-representation, where $\mathfrak{S}_{n}$ acts by permuting the particles.
We note that computer computations suggest that there is only one such subspace of $H_{n-1}\big(\UConf_{n}(K_{n+1, n-1})\big)$ for all $n$.
For a more detailed investigation of the homology of graph configuration space and symmetric group action on the underlying graph see \cite{ramos2026computing} and \cite{an2026torsion}.
\end{remark}

We show that the image of $\gamma_{s}$ under $\partial_{n}$ is a sum of these $\zeta_{T}$, giving a hint towards Lemma~\ref{lemma: Matrix description}. 

\begin{proposition} \label{prop: Wilson is here}
For any subset $S \subseteq B$ such that $|S|=n$, 
\[
\partial_{n}(\gamma_{S}) = (-1)^{n-1}\sum_{T \subseteq S, |T| = n-1} \zeta_{T}.
\]
In particular, none of the standard $(n-1)$-chains appearing in $\partial_n(\gamma_{S})$ contain a particle sitting on a vertex in $B$ or an edge.
\end{proposition}

\begin{proof}

Note that $S$ is of the form $S = \{v_{t_{1}},\ldots,v_{t_{n}}\}$. 
To begin, fix a bijection $\sigma:S \cup \{\star\} \rightarrow A$, and consider $\partial_{n}(\eta_{\sigma})$.
By definition, this can be expressed as an alternating sum of the form
\[
\partial_{n}(\eta_\sigma) = \sum_{i=1}^{n}(-1)^{i-1}\partial_{n}
\left(h_{t_{i},\sigma(t_{i})}-h_{\sigma(t_{i}),t_{i}}\right) \bigotimes_{1\le j\le n|j\neq i}\left(h_{t_{j},\sigma(t_{j})}-h_{\sigma(t_{j}),t_{j}}\right).
\]
Since $\partial_{n}\left(h_{t_{i},\tau(t_{i})}-h_{\tau(t_{i}),t_{i}}\right)=v_{\sigma(t_{i})}-v_{t_{i}}$, gathering like terms shows that
\[
\partial_{n}(\gamma_{S}) = \sum_{i = 1}^n (\Delta_i^A - \Delta_i^B),
\]
where,
\[
\Delta_{i}^{A} = \sum_\sigma \sgn(\sigma)(-1)^{i-1}\left(v_{\sigma(t_i)}\otimes \eta^{(i)}_\sigma \right), \text{ and }
\Delta_{i}^{B} = \sum_\sigma \sgn(\sigma)(-1)^{i-1} v_{t_{i}}\otimes\left(\eta^{(i)}_\sigma \right).
\]
Here, we used $\eta_{\sigma}^{(i)}$ to denote $\eta_\sigma$ with its $i$-th factor, $h_{t_{i},\sigma(t_{i})}-h_{\sigma(t_{i}),t_{i}}$, removed. 
Our proof will be completed once we can prove the following two claims:
\begin{enumerate}
    \item $\Delta_i^B = 0$ and,
    \item $\Delta_i^A = (-1)^{n-1}\zeta_{T}$ where $T \subseteq B$ is $S-\{v_{t_i}\}$.
\end{enumerate}

For the first claim, observe that for any $i$, the collection of all possible bijections $\sigma: S \cup \{\star\} \to A$ has an involution which is defined by precomposition with the transposition swapping $\star$ and $t_i$. 
This involution has no effect on the other elements of $S$, and so $\eta_\sigma^{(i)}$ is entirely unchanged while the $\sgn$-term picks up a factor of $-1$. 
This proves the first claim above.

For the second claim, note that, fixing $i$, a permutation $\sigma$ induces an injection $\tau:T \hookrightarrow A$ where $T = \{v_{t_{1}},\ldots,v_{t_{i-1}},v_{t_{i+1}},\ldots,v_{t_{n}}\}$. 
The permutation $\sigma$ and the index $i$ carry the information of the original images $\sigma(v_{t_{i}})$ and $\sigma(\star)$.
Now observe that the permutation $\sigma_{\tau}$, as we defined it above, is given in one line notation by
\[
\sigma_{\tau} = \big(\sigma(t_1)\,\cdots\,\sigma(t_{i-1})\, \,\sigma(t_{i+1})\,\ldots\, \sigma(t_{n})\,\sigma(t_i)\,\sigma(\star)\big).
\]
this differs from $\big(\sigma(t_1)\,\ldots\,\sigma(t_n)\,\sigma(\star)\big)$, the one line representation of $\sigma$, by a cyclic permutation of length $n-i+1$. 
In particular,
\[
\sgn(\sigma) = (-1)^{n-i}\sgn(\sigma_\tau).
\]
Thus, the term $(-1)^{i-1}\sgn(\sigma)$ appearing in $\Delta_i^A$ can be rewritten as $(-1)^{n-1}\sgn(\sigma_\tau)$. 
From here, the conclusion of the second claim follows through simple algebra and the definitions of all involved terms.
\end{proof}

\begin{remark}
    Critical to the above calculation was the fact that the terms with $B$ vertices all cancel each other. 
    This is exactly caused by the fact that when one starts with a matching of $A$ and $B$ of size $n$, there is precisely one vertex of $A$ that is unsaturated. 
    This aspect of the combinatorics has now appeared a number of times in the calculations we have done. 
    For instance, it is the key cog in the proof of Proposition \ref{prop:Two moves}.
\end{remark}

As an aside, we see that  one immediate corollary to this proposition is the ability to explicitly describe the torsion class $\gamma$.

\begin{corollary}
If $n+1\le b\le 2n-1$, the class,
\[
\frac{(-1)^{n-1}}{b-n+1}\partial_n(\gamma) = \frac{1}{b-n+1}\sum_{S \subseteq B\big||S|=n}\sum_{T \subseteq S\big||T|=n-1} \zeta_{T}
\]
is $(b-n+1)$-torsion in $H_{n-1}\big(\UConf_n(K_{n+1,b})\big)$.
\end{corollary}

With Proposition~\ref{prop: Wilson is here} in mind, we are ready to choose our bases for $US(K_{n+1,b})_{n}$ and $US(K_{n+1,b})_{n-1}$ that will reveal the Wilson matrix inside of $\partial_n$.
We begin with $US(K_{n+1,b})_{n}$.

\begin{proposition}\label{prop: Basis for Sw_n}
    The following two classes of $n$-chains collectively form an integral basis for $US(K_{n+1,b})_{n}$:
    \begin{enumerate}
        \item The standard basis vectors for $US(K_{n+1,b})_{n}$, excluding those of the form $St(S)$ for $S \subseteq B$ of size $n$.
        \item The chains $\gamma_S$, for each $S \subseteq B$ of size $n$.
    \end{enumerate}
\end{proposition}

\begin{proof}
The chain $\gamma_{S}$ contains the vector $St(S)$ defined in Definition~\ref{def:standard matching} with coefficient $\pm 1$ by definition.
Moreover, if $S \neq S'$ then $\gamma_{S}$ does not contain the chain $St(S')$.
\end{proof}

We will refer to the two classes defined by Proposition \ref{prop: Basis for Sw_n} as \textbf{type one} and \textbf{type two} basis vectors, respectively.
These two types will allow us to reverse engineer our desired basis for $US(K_{n+1,b})_{n-1}$.
First, we note that type two vectors will yield part of a basis defined by the $\zeta_{T}$.

\begin{proposition}\label{prop:There's Wilson}
The vectors $\zeta_{T}$ are linearly independent. 
Moreover, viewed as a matrix between the space spanned by type two basis vectors and the space of vectors spanned by the $\zeta_{T}$, the differential $\partial_n$ is (up to a universal sign) in exact agreement with the Wilson matrix $W_{n-1,n}(b)$.
\end{proposition}

\begin{proof}
For each subset $T \subset B$ of size $n-1$, consider the $(n-1)$-chain consisting of the directed matching where $v_{i} \in A$ matches to $v_{t_{i}}$ for $1\le i\le n-1$, together the vertex $v_{n}$. 
This standard basis vector appears within $\zeta_{T}$ with coefficient $\pm 1$, and does not appear within any other $\zeta_{T'}$ for $T' \neq T$. 
This shows that these vectors must be linearly independent.

For the second statement, Proposition~\ref{prop: Wilson is here} tells us that for any $S\subset B$ of size $n$
\[
    \partial_{n}(\gamma_S)= (-1)^{n-1}\sum_{T \subset S, |T| = n-1} \zeta_{T}.
\]
Therefore, treating $\partial_{n}$ as a matrix and restricting to the type two basis vectors, which label the columns, then, if we label its rows by the $\zeta_{T}$, we obtain the Wilson matrix up to the universal sign $(-1)^{n-1}$.
\end{proof}

The above proposition illustrates precisely where the Wilson matrix appears in our computations. 
Ideally, one would like a basis for $US(K_{n+1,b})_{n-1}$ to be something like all vectors of the form $\zeta_{T}$, all vectors of the form  $\partial_n(\alpha)$ for $\alpha$ a type one basis element, and whatever else is needed to complete the basis. 
Unfortunately, it is not obvious that such a basis exists as we are working over $\bbZ$, and not all linearly independent sets can be expanded to a full basis. 
What remains for us to show is that the quotient of $US(K_{n+1,b})_{n-1}$ by the vectors $\zeta_{T}$ and $\partial_n(\alpha)$ is torsion-free.

\begin{proposition}\label{prop: torsion free quotient}
Let $U \subseteq US(K_{n+1,b})_{n-1}$ denote the subspace spanned by the collection of linearly independent vectors of the forms $\zeta_{T}$ and $\partial_{n}(\alpha)$ where $T \subseteq B$ has size $n-1$ and $\alpha$ is a type one basis vector for $US(K_{n+1,b})_{n}$. 
Then the quotient $US(K_{n+1,b})_{n-1}/U$ is torsion-free. 
\end{proposition}

\begin{proof}
Assume there is some $(n-1)$-chain $\chi$, an integer $m$, as well as integers $\{c_{\alpha}\}$ and $\{c_{T}\}$  such that
\[
m\chi= \sum_{\alpha}c_{\alpha} \partial_{n}(\alpha) + \sum_{T} c_{T} \zeta_{T}.
\]
In Proposition~\ref{prop: no edge factors in gammas} we proved that the $(n-1)$-chains $\zeta_{T}$ do not contain a term with an edge, and Propositions~\ref{prop: No B terms} and \ref{prop: gamma sum of gammas} further prove that they do not contain terms with a vertex from $B$.
Therefore, any piece of $\chi$ which has either of these two features must come from $\sum_{\alpha} c_{\alpha} \partial_{n}(\alpha)$. 
It follows that if $P \subseteq US(K_{n+1,b})_{n-1}$ is the subspace spanned by standard basis vectors that contain either an edge term or a vertex of $B$, and $\phi:US(K_{n+1,b})_{n-1} \to P$ is the standard projection, then
\[
m\phi(\chi) = \sum_{\alpha} c_{\alpha} (\phi\circ\partial_{n})(\alpha).
\]
We will show that the cokernel of $\phi \circ \partial_n$ is torsion-free.

By standard integral linear algebra, torsion in the cokernel of any transformation equals that of its transpose, so we opt instead to work with
\[
    \coker(\phi\circ \partial_n)^{\top} \cong US(K_{n+1,b})_{n}/\langle\text{rows of $\phi \circ \partial_n$}\rangle.
\]
Note that any standard basis vector of $US(K_{n+1,b})_{n}$ that is not a matching configuration is killed by this quotient. 
Indeed, if one starts with a degenerate basis vector $\alpha$ which has a half-edge $h$ that points at the source of another, then the $(n-1)$-chain that one obtains by parking a particle on $e(h)$ can only arise from $\alpha$. 
In other words, with respect to the standard bases, the differential $\phi \circ \partial_{n}$ has a row with a 1 in the column $\alpha$ and zeros elsewhere. 
This shows that $\alpha$ will die in the quotient by the row space. 
On the other hand, if instead $\alpha$ has two half-edges $h$ and $h'$ pointing at the same vertex, then we may once again examine the row corresponding to parking a particle along one of the two edges $e(h)$ and $e(h')$. 
This shows us that in the quotient, $\alpha$ is equivalent to a chain where one of the two half-edges has been reversed. 
As we just argued, this new chain has one half-edge pointing at the source of another and must equal zero in the quotient. 
Note that post composition with $\phi$ preserves $(n-1)$-chains involving a parked particle, so these two arguments are valid even after composition.

Next, consider any standard $(n-1)$-chain with either a parked particle or a particle sitting on a vertex of $B$.
There are precisely two matching configurations in $US(K_{n+1,b})_{n}$ that produce it upon applying $\partial_n$. 
This tells us that any matching configuration is equivalent (up to sign) to the chain where the half-edges change direction. Additionally, it tells us that any matching configuration obtained by replacing a half-edge from $v_{j} \in B$ with the half-edge from $v_{j}$ towards the unique unsaturated vertex in $A$ is equivalent (again, up to sign) with the original matching configuration.
A simple combinatorial argument then shows that the standard matchings $St(S)$, for $S \subseteq B$, generate the entire cokernel. 
The only thing left to show is that these generators are linearly independent. 
Specifically, we must make sure that it is not the case that any of the $St(S)$ are 2-torsion in the quotient $US(K_{n+1,b})_{n}/\langle\text{rows of $\phi \circ \partial_n$}\rangle$. To accomplish this, recall the elements $\gamma_S$ for $S \subseteq B$. 
We showed in Proposition~\ref{prop: Wilson is here} that
\[
    \partial_n(\gamma_S) = (-1)^{n-1}\sum_{T \subseteq S, |T| = n-1} \zeta_{T},
\]
where the elements $\zeta_{T}$ do not contain a vertex of $B$ nor an edge. 
In particular, $(\phi \circ \partial_n)(\gamma_S) = 0$, so for any $S$, the bilinear form $\langle \bullet, \gamma_S \rangle$ descends to a function on the cokernel of $(\phi \circ \partial_n)^\top$, where $\langle\bullet, \bullet \rangle$ is defined by making the standard basis of $US(K_{n+1,b})_{n}$ into an orthonormal basis. 
However, every matching configuration with $B$ side equal to $S$ appears as a summand of $\gamma_S$ with coefficient $\pm 1$. This shows that none of the chains $St(S)$ are zero in the cokernel, and thus the cokernel is torsion free as desired.

Returning to our original context, the equation
\[
     m\phi(\chi) = \sum_{\alpha} c_{\alpha} (\phi\circ\partial_n)(\alpha)
\]
now immediately implies that $\phi(\chi)$ is in the image of $\phi\circ\partial_n$ as we have shown that the cokernel of that map is torsion free. 
Thus, we can write $\phi(\chi) = \sum_{\alpha}c'_{\alpha}(\phi\circ\partial_n)(\alpha')$ and conclude that $ mc'_{\alpha} = c_{\alpha}$ for all $c_{\alpha}$. 
In particular, $m$ divides the $c_{\alpha}$. 
Coming back to  $m\chi = \sum_c \alpha_c \partial_nc + \sum_T \beta_T \zeta_{T}$, we may subtract and factor to conclude that $mx' = \sum_T \beta_T \zeta_{T}$ for some $x'$. 
But we know that each of the $\zeta_{T}$ contains a standard basis vector with coefficient $\pm1$ that none of the others do comparing the coefficients of $x'$ at these basis vectors the necessarily implies that $m$ divides $\beta_T$. 
This concludes the proof.
\end{proof}

\begin{remark}
    It is worthwhile to take a second and note that in every aspect of what we have built here, the most commonly repeating motif is this observation that every $(n-1)$-chain with a parked particle or a particle sitting on a vertex of $B$ can come from at most two possible $n$-chains. This very simple observation, which is forced by the fact that $A$ has $n+1$ vertices, is pivotal to everything we have proven. It gives the authors the strong impression that all of this torsion we have built is somehow less reflective of some deep topological truth, and more about some miracle or strange coincidence of combinatorics.
\end{remark}

Proposition~\ref{prop: torsion free quotient} allows us to complete our proof of Lemma~\ref{lemma: Matrix description}.

\begin{proof}[Proof of Lemma~\ref{lemma: Matrix description}]
By Proposition~\ref{prop: Basis for Sw_n} there is a basis for $US(K_{n+1,b})_{n}$ consisting of the standard basis vectors for $US(K_{n+1,b})_{n}$ not of the form $St(S)$ for $S \subseteq B$ of size $n$, and the  chains $\gamma_S$, for each $S \subseteq B$ of size $n$.
Similarly, Proposition~\ref{prop: torsion free quotient} tells us that that $US(K_{n+1,b})_{n-1}$ has a basis consisting of the images of the standard basis vectors for $US(K_{n+1,b})_{n}$ not of the form $St(S)$ for $S \subseteq B$ of size $n$, the $\zeta_{T}$, and any basis for the complement of these.
The proof of Proposition~\ref{prop: torsion free quotient} shows that the type one basis vectors are isomorphic to their image under $\partial_{n}$, and Proposition~\ref{prop:There's Wilson} proves that $\partial_{n}$ sends the $\gamma_S$ to the $\zeta_{T}$ via the Wilson matrix, completing the proof.
\end{proof}

The description of $\partial_n$ given to us by Lemma~\ref{lemma: Matrix description} has led us to the proof of Theorem~\ref{theorem: torsion of all orders in unordered configuration space}, the complete description of the torsion in the penultimate homology groups of complete bipartite graphs $K_{n+1,b}$ where $b \geq n+1$.

\begin{proof}[Proof of Theorem~\ref{theorem: torsion of all orders in unordered configuration space}]
This entire statement is more-or-less immediate from the standard homological algebra fact that the torsion appearing in the homology group of any integral chain is entirely determined by the cokernel of the previous differential.
Indeed, for any integral chain complex $(C_{\bullet}, \partial_{\bullet})$, there is a natural exact sequence
\[
0 \to \ker(\partial_{n-1})/\im(\partial_{n}) \to C_{n-1}/\im(\partial_{n}) \to C_{n-1}/\ker(\partial_{n-1}) \to 0.
\]
Since $C_{n-1}/\ker(\partial_{n-1}) = \im(\partial_{n-1}) \subseteq C_{n-2}$ is necessarily a free module, this implies that
\[
\coker(\partial_{n}) \cong H_{n-1}(C_\bullet) \oplus \im(\partial_{n-1}),
\]
so any torsion in $H_{n-1}(C_\bullet)$ must arise in $\coker(\partial_{n})$.
In particular, if $(C_{\bullet}, \partial_{\bullet})$ is the unordered \'{S}wi\k{a}tkowski complex of $K_{n+1, b}$, Lemma~\ref{lemma: Matrix description} tells us that in weight $n$ 
\[
H_{n-1}\big(\UConf_n(K_{n+1,2n-1}))_\text{tors} \cong (\coker W_{n-1,n}(2n-1)\big)_\text{tors}.
\]
Wilson's Theorem, see Theorem~\ref{thm: Wilson}, completes the proof.
\end{proof}

\begin{remark}
In fact, Lemma~\ref{lemma: Matrix description} proves that we can replace the $2n-1$ with a general $b\ge n+1$ in the statement of Theorem~\ref{theorem: torsion of all orders in unordered configuration space} as is done in \cite[Theorem A]{an2026torsion}.
\end{remark}

\bibliographystyle{plain}
\bibliography{TorsionInGraphConfigurationSpace}

\end{document}